\documentclass[12pt]{amsart}
\usepackage[utf8]{inputenc}
\usepackage[a4paper,margin=23mm]{geometry}
\usepackage{amsmath,amssymb,mathtools,microtype}
\usepackage{xurl}
\usepackage[hidelinks]{hyperref}
\hypersetup{pdftitle={Fourier restriction for the hyperbolic paraboloid in three dimensions},
  pdfauthor={Faruk Temur}}
\allowdisplaybreaks[2]
\newtheorem{theorem}{Theorem}
\newtheorem{lemma}[theorem]{Lemma}
\newtheorem{proposition}[theorem]{Proposition}
\theoremstyle{definition}
\newtheorem{external}{External input}
\numberwithin{equation}{section}

\newcommand{\R}{\mathbb R}
\newcommand{\Z}{\mathbb Z}
\newcommand{\T}{\mathcal T}
\newcommand{\E}{\mathcal E}
\newcommand{\B}{\mathcal B}
\newcommand{\Pp}{\mathcal P}
\newcommand{\eps}{\varepsilon}
\newcommand{\dd}{\,d}
\newcommand{\wh}{\widehat}
\newcommand{\one}{\mathbf 1}
\newcommand{\ang}{\boldsymbol\theta}
\newcommand{\vel}{\boldsymbol\rho}
\newcommand{\rad}{\boldsymbol w}
\newcommand{\ls}{\lesssim_*}
\newcommand{\gs}{\gtrsim_*}
\newcommand{\eqs}{\asymp_*}
\newcommand{\ip}[1]{\langle #1\rangle}
\DeclareMathOperator{\supp}{supp}
\DeclareMathOperator{\diag}{diag}
\newcommand{\arxiv}[1]{\href{https://arxiv.org/abs/#1}{\mbox{arXiv:#1}}}
\newcommand{\oaipaper}[1]{\href{https://mathcommunity.github.io/oai-math-revised/papers/#1-September-24-2026/}{manuscript}}

\title[Fourier restriction for the hyperbolic paraboloid]
{Fourier restriction for the hyperbolic paraboloid\\ in three dimensions}
\author{Faruk Temur}
\address{Department of Mathematics\\
Izmir Institute of Technology, Urla, Izmir, 35430, Turkey}
\email{faruktemur@iyte.edu.tr}
\date{December 24, 2026}
\subjclass[2020]{Primary 42B10; Secondary 42B25}
\keywords{Fourier restriction, hyperbolic paraboloid, bilinear decoupling, wave packets}

\AtBeginDocument{\begingroup\fontsize{7}{8}\selectfont\endgroup}
\begin{document}
\begin{abstract}
We deduce the $L^q$ to $L^p$ extension estimate for compact pieces of the
hyperbolic paraboloid in $\R^3$, for $p>3$ and $q\geq p/(p-2)$, from the
geometric propagation theorem of OpenAI and the bilinear refined decoupling
theorem of Demeter and Wu. The main estimate is a local cubic inequality
with right hand side $C_\eps R^\eps\|f\|_\infty\|f\|_2^2$.
The presence of lines on the surface leads us to use rectangles of
different eccentricities at successive stages of the wave packet decomposition.
On the line $q=p/(p-2)$ we obtain the estimate on the whole surface
with respect to the measure $\dd u\dd v$, by a theorem of Stovall.
\end{abstract}
\maketitle

\section{Introduction}

Let $S$ be the hyperbolic paraboloid given by
\[
 S=\{(u,v,uv):(u,v)\in\R^2\}.
\]
We write $e(t)=e^{2\pi it}$ and consider the Fourier extension operator
\[
 Ef(x,y,t)=\int_{\R^2}f(u,v)e(xu+yv+tuv)\dd u\dd v .
\]
Initially we take $f$ to be a bounded measurable function of compact support.
Our main result is the following.

\begin{theorem}\label{main}
Assume External inputs~\ref{geo} and \ref{dec} of Section~\ref{inputs}. Let $3<p<\infty$.
Then
\begin{equation}\label{scale}
 \|Ef\|_{L^p(\R^3)}\leq C_p\|f\|_{L^{p/(p-2)}(\R^2)} .
\end{equation}
Consequently, for any bounded rectangle $D\subset\R^2$ and
$q\geq p/(p-2)$ we have
\begin{equation}\label{compact}
 \|Ef\|_{L^p(\R^3)}\leq C_{p,q,D}\|f\|_{L^q(D)},\qquad
 \supp f\subset D .
\end{equation}
\end{theorem}

The case $p=\infty$, $q=1$ follows immediately by integration. The
measure on $S$ in \eqref{scale} is the image of Lebesgue measure under
the parametrization above. On a compact piece, \eqref{compact} holds also
with surface measure, since its density is $(1+u^2+v^2)^{1/2}$. By a
linear change of variables the same result holds for the graph of any
nondegenerate indefinite quadratic form in two variables.

To see the necessity of the conditions in \eqref{compact}, let $f$ be the
characteristic function of $[0,a]\times[0,b]$. Then $|Ef|\gtrsim ab$ on the
set
\[
 |x|\leq c/a,\qquad |y|\leq c/b,\qquad |t|\leq c/(ab),
\]
where $c$ is a sufficiently small absolute constant. Thus
$(ab)^{1-2/p}\lesssim (ab)^{1/q}$. We may let $a$ and $b$ tend to zero
independently. On the whole surface we may also let $ab$ tend to infinity,
which gives equality of the two exponents. To see why $p>3$, take a smooth
function of compact support equal to one on a disk. For $(u_0,v_0)$ in
a smaller disk, stationary phase gives, uniformly as $t\to\infty$,
\[
 Ef(-tv_0,-tu_0,t)=e(-tu_0v_0)\big(t^{-1}+O(t^{-2})\big).
\]
The corresponding set of $(x,y)$ has measure comparable to $t^2$.
It follows that the cubic integral diverges logarithmically.

Lee \cite{Lee} and Vargas \cite{Vargas} independently proved a bilinear
restriction estimate for functions supported in rectangles separated in
both coordinates. They obtained \eqref{compact} for $p>10/3$ and
$q>p/(p-2)$. Stovall \cite{Sto} proved a bilinear to linear implication
which allows one to reach the line $q=p/(p-2)$. For results on more
general surfaces of negative Gaussian curvature we refer to Guo and
Oh \cite{GO}, and Buschenhenke, M\"uller and Vargas \cite{BMV}.
Demeter and Wu \cite{DW} proved a bilinear refined decoupling estimate
for $S$ and obtained the diagonal estimate for $p>22/7$.
Guo, Liu and Xi \cite{GLX} obtained the range $p>22/7$, $q>p/(p-2)$
for smooth surfaces of negative curvature. Craig and Stovall \cite{CS}
obtained the estimate on the line of scaling for $p>22/7$ under a
finite type or polynomial hypothesis.

The main part of the proof of Theorem~\ref{main} consists in proving
the following estimate. Here $B_R$ denotes an arbitrary ball of radius
$R$ in $\R^3$.

\begin{theorem}\label{local}
Assume External inputs~\ref{geo} and \ref{dec}.
For each $\eps>0$, $R\geq2$ and $\supp f\subset[-1,1]^2$, we have
\begin{equation}\label{cubic}
 \int_{B_R}|Ef(x,y,t)|^3\dd x\dd y\dd t
 \leq C_\eps R^\eps\|f\|_\infty\|f\|_2^2 .
\end{equation}
\end{theorem}

We explain the difficulty in applying the argument for the sphere
in \cite{OAI} to the present problem. For $v=0$ the phase $xu+yv+tuv$
reduces to $xu$. In particular
\[
 \frac1K\int_0^K\left|\sum_{j=1}^K e(jx/K)\right|^4\dd x
 =\#\{j_1+j_2=j_3+j_4:1\leq j_i\leq K\}\asymp K^3 .
\]
The square of the sum of the squares of the absolute values of the
summands is $K^2$. The same example can be given with functions by
replacing each point mass by a smooth nonnegative bump of integral
one supported in a disk about that point. As the radii tend to zero
the extensions converge uniformly on bounded sets for each fixed $K$.
Thus a linear fourth moment estimate for square caps encounters a
difficulty even along a single line of $S$.

There are two simple observations which are useful in overcoming this
difficulty. If two parts of a sum are large and their supports are
separated in both variables, we can estimate their product by the
bilinear theorem of Demeter and Wu. If there is no such pair, a strip
parallel to one of the axes, or the intersection of two such strips,
accounts for a large part of the sum. In the case of a strip we subdivide
in one variable only. Indeed, on writing $u=u_0+\theta_1 u'$,
$v=v_0+\theta_2 v'$, the part of the phase of degree two is precisely
$t\theta_1\theta_2 u'v'$. Thus the time interval corresponding to the
rectangle has length $(\theta_1\theta_2)^{-1}$, however large
$\theta_1/\theta_2$ may be.

We use the geometric theorem and the idea of measuring the concentration
of packets by ellipses from \cite[Sections 2 and 7]{OAI}. In using paths
of packets and counting at fixed times we were also influenced by
Zhao and Zhao \cite{ZZ}. In Section~\ref{selection} we choose the rectangles
starting with the values of $Ef$ to be estimated. At each stage we use the
Fourier coefficients of the original function $f$. In particular,
choosing one of the two factors of a bilinear expression will not
require replacing $f$ by a sum of packets from that factor.

Here is the reason for the exponent three in our argument. Suppose that
$N$ coefficients of size $\lambda$ correspond to intervals of length
$r$, and denote their density, defined in \eqref{density}, by $d$.
The quantity to be estimated is
\[
             r^{3/2}N\lambda^3 d^{1/2}.
\]
On passing from long intervals to short intervals we obtain two
inequalities, one for $N\lambda^2$ and the other for $N\lambda^4$.
Their product leaves just two counting factors, the number of possible
times and the number of paths ending at one packet. Both are cancelled
by the estimate for $d$. The inequalities of Sections~\ref{paths} and \ref{capacity} giving this cancellation are
\eqref{product} and \eqref{densitygain}. The geometric theorem requires
information on the distribution of the times at every intervening
scale. We obtain this information on a suitable interval of scales in
Section~\ref{find}. Finally, in Section~\ref{remove} we remove the loss
$R^\eps$ and apply the theorem of Stovall.

\section{Preliminaries}\label{inputs}

We write $\xi=(u,v)$, $z=(x,y)$ and $\phi(\xi)=uv$. The Fourier
transform is given by $\wh g(\xi)=\int g(x)e(-x\cdot\xi)\dd x$.
For a vector $a=(a_1,a_2)$ with positive coordinates, $[a]$ denotes
$[-a_1,a_1]\times[-a_2,a_2]$. Multiplication and division of two vectors
in the plane will be coordinatewise unless a scalar product is indicated.
We write $\ip{x}=1+|x|$. Intervals in a dyadic partition are closed on
the left and open on the right.

For $1<q<\infty$ let $q'=q/(q-1)$.
We use $X\lesssim Y$ if $X\leq CY$ for some constant $C$, and
$X\asymp Y$ if also $Y\lesssim X$. In the proof of the local estimate
we argue by contradiction along sequences of dyadic integers
$R\to\infty$. We write $X\ls Y$ if $X\leq R^{o(1)}Y$, and $X\eqs Y$
if $X\ls Y$ and $Y\ls X$. Equivalently, $X\eqs Y$ means
$X=R^{o(1)}Y$, where the factor may be greater or less than one.
A subset $A'$ of a finite set $A$ will be
called large if $\#A'\eqs\#A$. All nonzero quantities to which we apply
dyadic pigeonholing are between $R^{-C}$ and $R^C$ for some fixed $C$.
Thus a dyadic pigeonholing retains a large subset. All estimates with
the symbol $\ls$ are uniform in the members of the finite collections
under consideration. The number of scales is kept fixed when taking
these limits. We shall also use the same convention with $M$ in place
of $R$ when $\log_R M$ has a positive finite limit.

\subsection{A geometric estimate}
Fix $0<\kappa<1/10$. For a centred ellipse $F$ of semiaxes $L\geq w$
in the plane put
\[
 W(F)=L^{1+\kappa}w^{1-\kappa}.
\]
In each of the following tests the centres of the two ellipses may be
chosen independently. Their axes have the same directions.

\begin{external}[{\cite[Theorem 2.2]{OAI}}]\label{geo}
Let $0<s\leq1$ and $\zeta>0$. There is an $\epsilon_0>0$ such that
the following holds for each fixed $1\leq D_0<\infty$. Let $M=2^m$
tend to infinity. Let $U,V$ be bounded random vectors in $\R^2$
determined by a label $v$, and let $T$ take values in
$\{0,1/M,\ldots,(M-1)/M\}$. Given $v$, suppose the distribution of $T$
satisfies
\begin{align}
 \#\{I\in\mathcal D_j:\Pr(T\in I\mid v)>0\}
     &\leq M^{\epsilon_0}2^{sj},\notag\\
 \max_{I\in\mathcal D_j}\Pr(T\in I\mid v)
     &\leq M^{\epsilon_0}2^{-sj}\qquad (0\leq j\leq m),\label{timereg}
\end{align}
where $\mathcal D_j$ is the partition of $[0,1)$ into intervals of
length $2^{-j}$. Suppose further that
\[
 \Pr(U\in u+F,\ V\in z+F)\leq K_0 W(F)
             \qquad(M^{-D_0}\leq w\leq L\leq1).
\]
There is a measure $\nu$ dominated by the joint law of $(v,T)$,
of mass at least $M^{-o(1)}$, such that simultaneously for all mesh
points $t$, centres $u,z$ and $M^{1-D_0}\leq w\leq L\leq1$,
\begin{equation}\label{geoout}
 \nu\{T=t,\ U\in u+F,\ V+tU\in z+M^{-1}F\}
 \leq M^{-1-2s+10\kappa+\zeta+o(1)}K_0 W(F).
\end{equation}
\end{external}

We give the deduction from \cite[Theorem 2.2]{OAI} since it is
important that $\epsilon_0$ be chosen before $D_0$. In the notation
of \cite[Section 2.1]{OAI} we have
\[
 q_*=\lim_{\epsilon\to0+}\inf_{1\leq D<\infty}q(\epsilon,D)
              \geq 1+2s-10\kappa .
\]
Choose $\epsilon_0>0$ so that the infimum for $\epsilon=\epsilon_0$
is greater than $1+2s-10\kappa-\zeta$. Thus, for each fixed $D_0$,
we can use the latter exponent in (2.3) of \cite{OAI}. Indeed it is
strictly less than the supremum defining $q(\epsilon_0,D_0)$.
The time $T_1$ in that estimate is the left endpoint of the interval
of length $1/M$ containing $T$, hence is $T$ itself. Also
$X_t=V+tU$, and the lower bound for the minor axis is
$M^{-(D_0-1)}$. This gives \eqref{geoout} with the same measure for
all the tests. The constant $K_0$ may depend on the instance.

For later use observe that, given any $\omega>0$, we can take
$\nu$ of mass at least $M^{-\omega}$ and replace the factor
$M^{o(1)}$ in \eqref{geoout} by $M^\omega$, for all sufficiently
large $M$. Otherwise, choosing one exception at each of a sequence
of increasing values of $M$ contradicts the assertion just obtained.
Here the threshold for $M$ may depend on $D_0$ and $\omega$, as in
\cite[Section 2.2]{OAI}.

We record a counting consequence which will allow us to select whole
sets of paths at a time.

\begin{lemma}\label{atoms}
Let $\Gamma$ be a finite set of pairs $(v,t)$ with the uniform
probability measure. Each $v$ determines two vectors $U_v,V_v$ and occurs
with at most $P$ different times. Assume \eqref{timereg}, and suppose
that for all $F$ with $w\geq\delta$,
\[
 \#\{v:U_v\in u+F,\ V_v\in z+F\}\leq d W(F).
\]
Let $B\geq1$ bound the lengths of all the vectors. Suppose $B$ and
$\delta^{-1}$ are bounded by fixed powers of $M$. There is a large
subset $\Gamma'$ of $\Gamma$ such that, for $M\delta\leq w\leq L\leq B$,
\begin{align}
 &\#\{v:(v,t)\in\Gamma',\ U_v\in u+F,\
                           V_v+tU_v\in z+M^{-1}F\}\notag\\
 &\hspace{30mm}\ls P d\,M^{-1-2s+10\kappa+\zeta} W(F).
 \label{atomcount}
\end{align}
Here $B$ may be increased to any prescribed fixed power of $M$.
\end{lemma}

\begin{proof}
Write $\T_v=\{t:(v,t)\in\Gamma\}$. Given $v$ the probability of an
interval $I$ is $\#(\T_v\cap I)/\#\T_v$, whereas the probability
of the label $v$ is $\#\T_v/\#\Gamma\leq P/\#\Gamma$.
Choose a fixed $D_0\geq1$ so large that $B_0=M^{D_0}\delta\geq B$.
Divide both vectors by $B_0$. Since $B_0 M^{-D_0}=\delta$ and
$W(B_0 F)=B_0^2W(F)$, the initial estimate in External
input~\ref{geo} holds with $K_0=B_0^2Pd/\#\Gamma$.
On returning to the original coordinates the two lower bounds for the
minor axis become $\delta$ and $M\delta$, respectively.
Let $m_0$ be the mass of the measure in \eqref{geoout}. Retain the
pairs whose $\nu$-mass is at least $m_0/(2\#\Gamma)$. The discarded
pairs have total mass at most $m_0/2$. Since the mass of each pair
is at most $1/\#\Gamma$, at least $m_0\#\Gamma/2$ pairs remain.
Dividing \eqref{geoout} by the lower bound on their masses proves
\eqref{atomcount}. The factors $B_0^2$ and $B_0^{-2}$ cancel.
\end{proof}

By the uniformity observed above we may apply this lemma separately
in disjoint time intervals, with the same losses in all of them.

\subsection{Bilinear refined decoupling}
Two squares $\Omega_1,\Omega_2\subset[-1,1]^2$ are called transverse
if $|u_1-u_2|\asymp1$ and $|v_1-v_2|\asymp1$ whenever
$(u_i,v_i)\in\Omega_i$. We give the packet convention explicitly.
For dyadic $L\geq1$, $\alpha\in L^{-1}\Z^2$ and $X\in\R^2$, write
\[
 A_\alpha(X,T)=
 \left(\frac{X+T\nabla\phi(\alpha)}{L},\frac{T}{L^2}\right).
\]
Choose a Schwartz function $\psi$ with $\wh\psi\geq0$,
$\wh\psi=1$ on $[-1/4,1/4]^3$ and $\supp\wh\psi\subset[-1/2,1/2]^3$. A packet with label $(\alpha,h)$, $h\in\Z^3$,
is a scalar multiple of
\begin{equation}\label{profile}
 e(X\cdot\alpha+T\phi(\alpha))\psi(8A_\alpha(X,T)-h).
\end{equation}
The associated enlarged tube is given by
$|A_\alpha(X,T)-h/8|_\infty\leq L^\beta$, where $\beta>0$ is
sufficiently small depending on the loss in the next estimate.

\begin{external}[{\cite[Theorem 1.10]{DW}, \cite[Theorem 4.1]{KW}}]\label{dec}
For $i=1,2$ let $S_i=\sum_{w\in\T_i}P_w$ be finite sums of packets
of the form \eqref{profile}, including their coefficients, with
$\alpha+[0,L^{-1}]^2\subset\Omega_i$, where the two squares are
separated by at least $\delta>0$ in each coordinate. In each sum the coefficients corresponding to the same
label are added first. Let $Y$ be a union of disjoint balls of radius
$L$ in a ball of radius $L^2$. For $i=1,2$ let $m_i\geq1$ be such
that each small ball meets at most $m_i$ enlarged tubes from $\T_i$.
Then, for any $\eps>0$ and all sufficiently small $\beta>0$,
\begin{equation}\label{dw}
 \int_Y|S_1 S_2|^2
 \lesssim_{\eps,\beta,\delta} L^\eps
 \prod_{i=1}^2\left(m_i\sum_{w\in\T_i}\|P_w\|_4^4\right)^{1/2}.
\end{equation}
\end{external}

The estimate is due to Demeter and Wu. We use the formulation of
Kim and Wang since in \cite[Definition 1.9]{DW} there is also a
condition on the Fourier support of the whole sum. We explain the
passage to \eqref{dw}.

Put $R=L^2$ and $\theta=\alpha+[0,L^{-1}]^2$. In the notation of
\cite[Sections 2 and 3.1]{KW}, $L_\theta^{-1}(X,T)=A_\alpha(X,T)$
and $J_\theta=8^3/L^4$. Thus $\psi_{\theta,h}$ is just
\eqref{profile} multiplied by $J_\theta^{1/2}$, which we include
in the coefficient. The Fourier support of \eqref{profile} is
contained in the set of points
\[
 \left(\alpha+\frac{\sigma}{L},
 \phi(\alpha)+\frac{\nabla\phi(\alpha)\cdot\sigma}{L}
                         +\frac{\tau}{L^2}\right),
             \qquad |(\sigma,\tau)|_\infty\leq4 .
\]
Indeed this follows by taking the transpose of $8A_\alpha$.
The difference of the last coordinate from $\phi(\alpha+\sigma/L)$
is $(\tau-\sigma_1\sigma_2)/L^2$. Thus we have a fixed enlargement
of the cap, as allowed at the beginning of \cite[Section 4]{KW}.
In particular the coefficients in the two sums can be arbitrary.

The tube denoted by $2T_{\theta,h}$ in \cite{KW} is given by
\[
             |A_\alpha(X,T)-h/8|_\infty\leq R^{\eps_0}.
\]
Use \cite[Theorem 4.1]{KW} with loss $R^{\eps/2}$ and take
$\eps_0$ sufficiently small that $2\eps_0<\beta$. The tubes counted
there are contained in the ones counted here.

There is a minor point concerning the multiplicities. As in
\cite[Definition 1.9]{DW} we take $m_i\geq1$. Indeed a packet need
not vanish on a ball disjoint from its enlarged tube. In applying
\cite[Theorem 4.1]{KW} we need only the case in which both maxima
in that theorem are positive. To see this suppose that the first
maximum is zero, the families and $Y$ being nonempty. For one of
the squares $\theta$ of the first family take $h$ to be a nearest
lattice point to $8A_\alpha(X,T)$ at the centre of one of the balls.
Add the packet \eqref{profile} with this label and coefficient
$\lambda\ne0$. The first maximum is now one. Doing the same for the
second family if necessary and letting $\lambda$ tend to zero gives
\eqref{dw}, since the sums converge in $L^4$.

\smallskip
\noindent\emph{Dependence on the separations.}
In Section~\ref{sampling} we will have $\delta=1/32$. We show
that for any fixed $\delta>0$ it suffices to have the estimate for
two fixed transverse squares.
Indeed, subdivide $[-1,1]^2$ into squares of side at most
$\delta/100$ and group the terms according to the square containing
$\alpha$. By the triangle inequality in $L^2$ we can fix one such
square from each family at a cost depending only on $\delta$.
Let $a$ be the midpoint of their centres and $d$ the difference
of the centres, taken in the order second minus first.
Thus $|d_j|\geq 99\delta/100$. Put
\[
 \alpha=a+d\omega,\qquad X'=d(X+T\nabla\phi(a)),\qquad
 T'=d_1d_2T .
\]
Apart from a common modulation the phase in \eqref{profile} becomes
$X'\cdot\omega+T'\phi(\omega)$. The Jacobian $(d_1d_2)^2$ occurs
on both sides of \eqref{dw} with the same power. The two sets of
$\omega$ lie in squares of side $1/16$ about $(-1/2,-1/2)$ and
$(1/2,1/2)$.

Take $L'=cL$ for a sufficiently small dyadic $c$ depending on
$\delta$. For large $L$ let $\alpha'$ be the lower left corner of
the grid square of side $1/L'$ containing $\omega$. The new squares
are contained in the squares of side $1/2$ about the above two
points. In the new coordinates the horizontal displacement in the
Fourier support from $\omega$ is at most $4/(L|d_j|)$ in coordinate
$j$, and the vertical displacement from the surface is at most
$20/(L^2|d_1d_2|)$. Thus the Fourier support lies in a fixed
enlargement of the new cap. In fact on writing the new frequency
as $(\alpha'+\sigma'/L',\phi(\alpha')+\nabla\phi(\alpha')\cdot
\sigma'/L'+\tau'/(L')^2)$ we have
\[
 |\sigma'_j|\leq1+4c/|d_j|,\qquad
 |\tau'-\sigma'_1\sigma'_2|\leq20c^2/|d_1d_2|.
\]

Write $A'$ for the map with $L'$ in place of $L$. We have
\[
 A'_{\alpha'}(X',T')=B A_\alpha(X,T),
\]
where $B$ is the diagonal map with entries $d_1/c,d_2/c,d_1d_2/c^2$
followed by the shear
\[
 (x,t)\longmapsto (x+tL'\nabla\phi(\alpha'-\omega),t).
\]
Both $B$ and $B^{-1}$ are bounded in terms of $\delta$. Taking $h'$
to be a nearest lattice point to $Bh$ we have
\[
 |8A'_{\alpha'}(X',T')-h'|_\infty
          \lesssim_\delta 1+|8A_\alpha(X,T)-h|_\infty .
\]
This gives the required rapid decrease about the new tube. For each $\alpha'$ there are
$O_\delta(1)$ choices of $\alpha$ and for each of these there are
$O_\delta(1)$ choices of $h$ giving the same $h'$. We can therefore
split the sums into a bounded number of sums with distinct labels.

Cover the image of each small ball by $O_\delta(1)$ balls of radius
$L'$ meeting it. By the disjointness of the original balls each
covering ball meets only $O_\delta(1)$ others. We can thus split
them into disjoint families and, by grouping their centres in cubes
of side $(L')^2/4$, suppose also that each family lies in a ball
of radius $(L')^2$. This costs only a constant depending on
$\delta$. If a new enlarged tube meets one of the covering balls,
at the centre of the corresponding original ball we have
\[
 |A_\alpha(X,T)-h/8|_\infty
 \lesssim_\delta 1+(L')^{2\eps_0}=o(L^\beta)
\]
as $L$ tends to infinity, since moving a distance $O_\delta(L)$
changes $A_\alpha$ by $O_\delta(1)$. Thus the same $m_i$ suffice. Applying
\cite[Theorem 4.1]{KW} at scale $(L')^2$ to each of the resulting
families and summing gives \eqref{dw}.

For bounded $L$ let $b_w$ denote the coefficient of $P_w$. There
are $O(L^2)$ choices of $\alpha$ and
$\sum_{h\in\Z^3}|\psi(y-h)|^{4/3}$ is bounded uniformly in $y$.
Thus by H\"older's inequality
\[
 \|S_i\|_\infty\lesssim L^{3/2}
       \Big(\sum_{w\in\T_i}|b_w|^4\Big)^{1/4},\qquad
 \|P_w\|_4^4=|b_w|^4 L^4\|\psi\|_4^4/8^3 .
\]
Since $|Y|\lesssim L^6$ and $m_i\geq1$, this proves \eqref{dw}
for the remaining values of $L$.

\section{Fourier coefficients on rectangles}\label{frames}

It suffices for now to suppose that $f$ is supported in a sufficiently
small fixed square $D$ about the origin and $\|f\|_\infty\leq1$.
We may assume $|D|\leq1$. Let $\chi_0$ be a real smooth function
supported in $(-1,1)$, equal to one near zero, such that
$\sum_{j\in\Z}\chi_0(t-j)^2=1$. For instance divide a nonnegative
smooth bump, positive on $[-1/2,1/2]$ and supported in $(-1,1)$,
by the square root of the sum of the squares of its integer translates.
Put $\chi=\chi_0\otimes\chi_0$ and take $D$ so small that $\chi=1$ on $D$.

Let $\ang=(\theta_1,\theta_2)$, where the $\theta_i$ are dyadic and
at most one. Associated with this rectangle are the quantities
\begin{equation}\label{widths}
 r=(\theta_1\theta_2)^{-1},\qquad
 \vel=(\theta_2,\theta_1),\qquad
 \rad=r\vel=(\theta_1^{-1},\theta_2^{-1}).
\end{equation}
We use indices $b=(I_b,\nu_b,z_b)$, where $I_b$ is a dyadic time
interval of length $r$ with left endpoint $t_b$,
$\nu_b\in\ang\Z^2$ and $z_b\in\frac18\rad\Z^2$. Write
\[
 U_b=-\nabla\phi(\nu_b),\qquad
 \chi_b(\xi)=\chi((\xi-\nu_b)/\ang).
\]
Thus $z_b+(t-t_b)U_b$ is the position at time $t$ of the centre of the
packet. Its velocity ranges over a rectangle of half-widths $\vel$
as the frequency ranges over $\nu_b+[\ang]$. Define
\begin{equation}\label{coeff}
 c_b=\int f(\xi)\chi_b(\xi)e(z_b\cdot\xi+t_b\phi(\xi))\dd\xi.
\end{equation}
For each $I$ of length $r$, Fourier inversion and Parseval's identity give
\begin{align}
 f(\xi)&=\frac r{64}\sum_{I_b=I}c_b\chi_b(\xi)
                e(-z_b\cdot\xi-t_b\phi(\xi)),\label{synth}\\
 \sum_{I_b=I}|c_b|^2&=\frac{64}{r}\|f\|_2^2 .\label{parseval}
\end{align}
Indeed, for a fixed centre $\nu_b$ expand $f\chi_b e(t_b\phi)$ on
the rectangle about $\nu_b$ with sides $8\theta_1,8\theta_2$.
The sum of the squares of its coefficients in the normalization
\eqref{coeff} is $(64/r)\|f\chi_b\|_2^2\lesssim r^{-2}$.
Multiplying the expansion by $\chi_b e(-t_b\phi)$ and summing in
$\nu_b$ proves \eqref{synth} in $L^2$. By duality the operator on the
right of \eqref{synth}, acting on arbitrary coefficients in $\ell^2$,
has norm at most $\sqrt r/8$.

\subsection{The density of a set of coefficients}
Put $\delta=r^{-1/2}$ and
\[
 A=\diag(\delta/\rho_1,\delta/\rho_2).
\]
We have $\det A=1$ and $A[\vel]=[-\delta,\delta]^2$.
Call a centred ellipse $F$ admissible at this scale if $AF$ has
minor semiaxis at least $\delta$. Equivalently, $F$ contains the
ellipse inscribed in $[\vel]$ with axes parallel to the coordinate
axes. Put $W_{\ang}(F)=W(AF)$.

Let $Q$ be a finite nonempty set of indices at this scale on which
$\lambda\leq |c_b|<2\lambda$. We define
\begin{align}
 d(Q)&=\sup_{I,F,u,z}
 \frac{\#\{b\in Q:I_b=I,\ U_b\in u+F,\ z_b\in z+rF\}}
      {W_{\ang}(F)},\label{density}\\
 G(Q)&=r^{3/2}\#Q\,\lambda^3 d(Q)^{1/2}.\label{G}
\end{align}
The supremum is over admissible ellipses and the indicated intervals
and translates. A test containing a single index gives $d(Q)\geq r$.
In particular, when $r=1$ we have $G(Q)\geq\#Q\,\lambda^3$.

At the other end of the argument we shall use
\begin{equation}\label{root}
 \lambda^2 d(Q)\lesssim r^{-1},\qquad
 G(Q)\lesssim r\sum_{b\in Q}|c_b|^2.
\end{equation}
In fact, at any given time there are $O(r|F|)$ velocity centres in
$u+F$. The fundamental cells have area $1/r$ and fit in a fixed
enlargement of this ellipse. For each centre the squared coefficient
sum is $O(r^{-2})$, as observed above. Now $|F|\lesssim W_{\ang}(F)$,
and the first estimate follows. The second follows from \eqref{G}.

We need the following simple observation since the geometric estimate
retains only a portion of the set to which it is applied.

\begin{lemma}\label{stable}
Suppose $r$ and $\#Q$ are polynomially bounded in $R$. After passing
to a subsequence, $Q$ has a large subset $Q_0$ such that
\begin{equation}\label{stableeq}
 d(Q')\eqs d(Q_0)
\end{equation}
for every large subset $Q'$ of $Q_0$, including on further subsequences.
\end{lemma}
\begin{proof}
For $j\geq1$ let $a_R(j)$ be the least value of $\log_R d(Q')$
over subsets of $Q$ with at least $R^{-1/j}\#Q$ elements.
These numbers are bounded since $r\leq d(Q')\leq r\#Q$.
Pass to a subsequence so that $a_R(j)\to a(j)$ for every $j$.
The $a(j)$ increase to a limit $a$. Choose $j_R\to\infty$ sufficiently
slowly that $a_R(j_R)\to a$, and take a minimizing subset $Q_0$.
Every large subset of $Q_0$ is eventually admissible in the minimum
for each fixed $j$. Its density exponent has lower limit at least
$a(j)$ for all $j$ and upper limit at most $a$ by inclusion.
\end{proof}

\subsection{Changing the rectangle}
We refer to indices for the shorter time interval as children and those
for the longer one as parents. Use subscripts $c,p$ for their respective
scales. For dyadic integers $L_1,L_2\geq1$, let
\begin{equation}\label{step}
 \ang_p=\ang_c/(L_1,L_2),\qquad
 \rad_p=(L_1,L_2)\rad_c,\qquad M=r_p/r_c=L_1L_2 .
\end{equation}
For a child $b$ we use the unique parent interval containing $I_b$.
We say that a parent $v$ in that interval is adjacent to $b$ if
\begin{equation}\label{near}
 |\nu_v-\nu_b|\leq 4\ang_c,\qquad
 |z_b-z_v-(t_b-t_v)U_v|\leq A_*\rad_p .
\end{equation}
Both inequalities are coordinatewise. The enlargement $A_*=R^{o(1)}$
is fixed before choosing any subsets of parents.

If a smooth multiplier $m_b$ is inserted in \eqref{coeff}, substitution
of \eqref{synth} on the parent grid gives $\sum_v c_v K_m(b,v)$, where
\begin{align}
 K_m(b,v)=\frac{r_p}{64}\int &\chi_b(\xi)\chi_v(\xi)m_b(\xi)
 \notag\\[-3pt]
 &{}\cdot e\big((z_b-z_v)\cdot\xi+(t_b-t_v)\phi(\xi)\big)\dd\xi .
 \label{matrix}
\end{align}
All multipliers used below have uniformly bounded derivatives in
$\omega$ after the substitution $\xi=\nu_v+\ang_p\omega$. Since
$|t_b-t_v|\theta_{p,1}\theta_{p,2}\leq1$, integration by parts gives
\begin{equation}\label{decay}
 |K_m(b,v)|\lesssim_N
 \ip{\frac{z_b-z_v-(t_b-t_v)U_v}{\rad_p}}^{-N}.
\end{equation}
The entry vanishes if the frequency condition in \eqref{near} fails.
There are $O(M)$ possible frequencies and the sum of the tail beyond
$A_*/2$ over the spatial lattice for each is $O_N(A_*^{2-N})$.
These estimates apply to any subset of the columns.

In what follows a negligible error is one smaller than any prescribed
inverse power of $R$. We explain our use of such errors. For fixed
positive $\omega$ take the enlargement to be $R^\omega$, and then
take $N$ large enough in \eqref{decay}. The sums have polynomial size
and $|c_v|\lesssim1$. For $\omega$ tending to zero we can require the
total error at the $j$th choice to be at most $R^{-j}$ by starting
that choice at a sufficiently large $R$. This gives an enlargement
$R^{o(1)}$. We make the same choice simultaneously for the Schwartz
tails and the small tube enlargement of Section~\ref{sampling}.

\section{Selection of the parent rectangles}\label{selection}

Fix an integer $n\geq4$ and $0<\eta<1/10$. Put
\[
 K=2^{\lfloor(\log_2 R)/(2n)\rfloor},\qquad
 H=2^{\lfloor\eta\log_2 K\rfloor}.
\]
These parameters have different uses. We subdivide into $H$ intervals
in each variable to find two separated squares. When such squares
exist, a much finer subdivision is used to apply \eqref{dw}. This
allows us to lose a fixed power of $H$ in this case.

\begin{lemma}\label{select}
Let $Q$ be a nonempty set of $N_c$ children of one scale with
$\lambda_c\leq|c_b|<2\lambda_c$. Suppose that the numbers of indices,
the coordinates, $r_c$ and $\lambda_c^{-1}$ are polynomially bounded
in $R$. There is a large subset of $Q$ and a set of $N_p$ parents of a
single scale with $\lambda_p\leq |c_v|<2\lambda_p$. We can join the
retained children to these parents by edges satisfying \eqref{near}
so that for some $k\geq1$ the number of parents of each child is
$R^{o(1)}k$ and the number of children of each parent is at most
$R^{o(1)}N_c k/N_p$. For each parent $v$ and
each child interval $I$ we have
\begin{align}
 \#\{b:I_b=I,\ b\text{ is joined to }v\}
    &\ls \Lambda M k\,\lambda_p^2/\lambda_c^2,\label{timebound}\\
 N_c\lambda_c^4&\ls\Lambda M^2 k N_p\lambda_p^4 .\label{fourth}
\end{align}
The possibilities for the subdivision and the loss are
\begin{align*}
 &(L_1,L_2)=(H,1),(1,H),(H,H), &&\Lambda=1,\\
 &L_j=K/d_j,\quad H^{-1}\leq d_j\leq32\text{ dyadic}, &&\Lambda=H^{C_0},
\end{align*}
where $C_0$ is absolute.
\end{lemma}

\begin{proof}
Use the variables $\zeta=(\xi-\nu_b)/\ang_c$ and write
\[
 1=\sum_{a\in\Z^2}\chi(H\zeta-a)^2.
\]
There are at most $C H^2$ terms on the support of $\chi_b$.
Call a term significant if the corresponding integral in
\eqref{coeff} is at least $\lambda_c/(10CH^2)$ in absolute value.
The sum of the absolute values of the remaining integrals is at most
$\lambda_c/10$. Fix a large absolute integer $C_1$, say $100$.

\smallskip
\noindent\emph{The case of a strip.}
Suppose there are no two significant terms whose indices differ by
at least $C_1$ in each coordinate. Fix one significant term. Every
significant term lies in one of fewer than $2C_1$ rows or fewer than
$2C_1$ columns through its neighbourhood. Sum the complete rows and
columns and subtract their intersections. This differs from $c_b$
by at most $\lambda_c/10$. One of the complete sums or a single
intersection therefore has absolute value $\gtrsim\lambda_c$.
It is important here that we included all terms in a row or column.
For example, summing over the second index gives the multiplier
$\chi_0(H\zeta_1-a_1)^2$ exactly.

If this case accounts for at least half the children, retain a large
set on which the same type of sum is chosen. For the multiplier just
displayed use $(L_1,L_2)=(H,1)$, for the other strip use $(1,H)$,
and for an intersection use $(H,H)$. The support meets $O(1)$ parent
frequency windows. For each such window at most $O(A_*^2)$ positions
are adjacent. By \eqref{matrix} and \eqref{decay} we may assign to
each child one adjacent parent with $|c_v|\gs\lambda_c$.
At a fixed time this parent has $O(1)$ possible child frequencies
and at most $R^{o(1)}M$ possible child positions by \eqref{step}.
There are $M$ possible times, hence at most $R^{o(1)}M^2$ children. Pigeonhole the parent amplitude and
then the number of assigned children per parent, retaining a large
set of children. We obtain the required degree bounds with $k=1$.
The two estimates follow from $\lambda_c\ls\lambda_p$ and
$N_c\ls M^2 N_p$.

\smallskip
\noindent\emph{The case of two separated squares.}
For each of the remaining children choose a pair of significant
terms with the stated separations. Denote their centres in the
$\zeta$ variables by $a^{(1)},a^{(2)}\in H^{-1}\Z^2$. Choose dyadic
$d_j$ so that
\begin{equation}\label{separate}
  4|a^{(1)}_j-a^{(2)}_j|\leq d_j<8|a^{(1)}_j-a^{(2)}_j|,
 \qquad j=1,2 .
\end{equation}
There are $O((1+\log H)^2)$ possibilities for $(d_1,d_2)$.
We keep a large set on which this pair of numbers is fixed.
The centres themselves may depend on $b$. Take
\begin{equation}\label{adapt}
 L_j=K/d_j,\qquad \Delta=d_1d_2,\qquad M=K^2/\Delta.
\end{equation}
These are integer subdivisions for large $R$. The reason for the
choice is that a change of variables making both separations comparable
to one will make both parent widths equal to $1/K$.

For $i=1,2$ let $m_{i,b}(\xi)=\chi(H(\zeta-a^{(i)}))^2$.
In each parent interval first use as columns the union of all
parents adjacent to at least one of the children under consideration.
The omitted part of each sum is negligible by \eqref{decay}. Only
polynomially many columns occur, so coefficients smaller than a
sufficiently small inverse power of $R$ may also be discarded.
Separate the remaining columns into dyadic classes according to
$|c_v|$. For each child choose one such class on each side giving
a sum of absolute value at least a constant times
$\lambda_c H^{-2}/(1+\log R)$. Pigeonholing this pair of classes
gives sets $P_1,P_2$ with amplitudes $\lambda_1,\lambda_2$ and a
common large set of children on which
\begin{equation}\label{large}
 F_i(b)=\sum_{\substack{v\in P_i\\I_v\supset I_b}}
         c_v K_{m_i}(b,v),\qquad |F_i(b)|\gs H^{-2}\lambda_c
                  \quad(i=1,2).
\end{equation}
A column present on both sides is regarded as two labelled copies.

\smallskip
\noindent\emph{Selection of columns.}
We need control of the degrees in both directions. We give the
details since deleting individual entries in different rows of
\eqref{large} can change the sums. Count every adjacent parent of
$P_i$, even if the multiplier for that row vanishes on its support.
Pigeonhole the two numbers of adjacent parents jointly into
$[k_i,2k_i)$, retaining a common set of children. A zero degree is
excluded by \eqref{decay}. Write $u$ for the common numerical lower
bound on $|F_i(b)|$ just obtained.

Put $\rho=\exp((\log R)^{2/3})$. At the beginning of a step let
$p_i=\#P_i$. Mark columns in $P_i$ adjacent to more than
$\rho N_c k_i/p_i$ of the current children. At most $2p_i/\rho$
columns are marked. For each row on each side either the sum over
the marked columns or that over the unmarked columns has absolute
value at least $u/2$. Retain a common pair of choices on at least
one fourth of the rows and keep all columns of the chosen kind on
each side. Pigeonhole both new degrees jointly as before, with lower
ends $k_i'$, and replace $u$ by $u/2$.

If both choices are unmarked and $k_i'\geq k_i/\rho$ on each side,
stop. The new populations $p_i'$ then satisfy
\[
 \deg(v)\leq \rho N_c k_i/p_i
       \leq \rho^2 N_c k_i'/p_i'\qquad(v\in P_i').
\]
Otherwise $p_1p_2k_1k_2$ decreases by a factor of at least
$\rho/2$, since $k_i'\leq k_i$ and $p_i'\leq p_i$.
This positive integer is initially polynomially bounded. Hence after
$O(1+(\log R)^{1/3})$ steps the procedure stops. Throughout these steps
the threshold is larger than a fixed inverse power of $R$, so the
exclusion of zero degrees is valid. The total factor lost in the
number of rows is at most
\[
     \big(C(1+\log R)^2\big)^{O(1+(\log R)^{1/3})}=R^{o(1)} .
\]
The lower bounds in \eqref{large} still hold. We keep the notation
$P_i,k_i$ for the resulting sets and degrees, and denote the remaining
children by $Q_0$.

\smallskip
\noindent\emph{Counting at a fixed time.}
Fix $v\in P_i$, a child interval and one of the $O(1)$ possible
child frequency centres. The positions of the children adjacent to
$v$ can be covered by $O((1+A_*)^2)$ rectangles of sides
$w_{p,1},w_{p,2}$. In one such rectangle choose a retained neighbour
$b_0$. In estimating all the sums on this rectangle it suffices to
use the at most $2k_i$ columns adjacent to $b_0$. Indeed, any omitted
column with nonzero frequency intersection is at distance at least
$(A_*-2)\rad_p$ in one of the spatial coordinates, in the sense of
\eqref{near}. Its contribution is covered by the tail estimate.

For a fixed multiplier $m$ appearing here the map from these columns
to all child coefficients at this time has squared operator norm at most
\[
 \frac{r_p}{64}\|m\|_\infty^2\frac{64}{r_c}\leq M
\]
by \eqref{synth} and \eqref{parseval}. Hence the sum of the squares
of the outputs is $O(M k_i\lambda_i^2)$. There are $O(H^2)$ possible
multipliers for this child frequency. By \eqref{large}, each retained
child contributes at least $R^{-o(1)}H^{-4}\lambda_c^2$ for its
own multiplier. Summing first in the multipliers and then in the
rectangles gives
\[
 \#\{b\in Q_0:I_b=I,\ b\text{ adjacent to }v\}
             \ls H^6 M k_i\lambda_i^2/\lambda_c^2.
\]

Finally, Lemma~\ref{samplelemma} below and \eqref{large} imply
\[
  N_c\lambda_c^4
  \ls H^{12} M^2
  \big(k_1\#P_1\lambda_1^4\,k_2\#P_2\lambda_2^4\big)^{1/2}.
\]
Choose the side for which $k_i\#P_i\lambda_i^4$ is larger and join
each retained child to all adjacent parents on that side.
This proves \eqref{fourth}, and \eqref{timebound} has already been
proved on both sides. We can take $C_0=12$.
\end{proof}

\section{The bilinear estimate for the coefficients}\label{sampling}

\begin{lemma}\label{samplelemma}
In the separated case of Lemma~\ref{select} we have
\begin{equation}\label{sample}
 \sum_{b\in Q_0}|F_1(b)F_2(b)|^2
 \ls H^4 M^2 (k_1 k_2)^{1/2}
               \prod_{i=1}^2(\#P_i\lambda_i^4)^{1/2}.
\end{equation}
\end{lemma}
\begin{proof}
Fix a parent interval with left endpoint $t_0$, a child frequency
$\nu$ and a pair of centres $a^{(1)},a^{(2)}$. Only columns meeting
the child frequency window and their respective cutoffs need to be
used. Denote these sets by $P_i^0$. We use
\[
 \xi=\nu+\ang_c\zeta,\qquad
 T=(t-t_0)/r_c,\qquad X=(z-(t-t_0)U_\nu)/\rad_c,\qquad
 U_\nu=-\nabla\phi(\nu).
\]
By \eqref{widths} the new phase, apart from constant and linear terms
accounted for by this change, is $X\cdot\zeta+T\phi(\zeta)$.
Let $\zeta_v=(\nu_v-\nu)/\ang_c$, $Z_v=z_v/\rad_c$.
By \eqref{matrix} each term of the sum, up to a common modulation,
is of the form
\begin{align}
 S_v(X,T)=b_v M\int &e((X-Z_v)\cdot\zeta+T\phi(\zeta))
       \chi((L_1,L_2)(\zeta-\zeta_v))\notag\\
       &{}\cdot m_i(\zeta)\dd\zeta,\qquad |b_v|=|c_v|/64 ,
 \label{packet}
\end{align}
where $m_i(\zeta)=\chi(\zeta)\chi(H(\zeta-a^{(i)}))^2$.
Here the factor $M$ comes from $r_p/r_c$ in \eqref{matrix}.
Put $S_i=\sum_{v\in P_i^0}S_v$.

\smallskip
\noindent\emph{The samples.}
At the selected points $T$ is an integer in $[0,M)$ and $X$ lies
on a translate of $\frac18\Z^2$ for each $T$. The Fourier transform
of $S_1S_2$ is a finite measure supported in a fixed compact set.
Let $\Phi$ be a Schwartz function whose Fourier transform equals one
on a neighbourhood of this set. Since $S_1S_2=\Phi*(S_1S_2)$,
Cauchy--Schwarz gives
\[
 |S_1 S_2|^2\leq\|\Phi\|_1\,|\Phi|*|S_1S_2|^2 .
\]
The sum of the translates of $|\Phi|$ at the selected points is uniformly
bounded. Let $Y$ be the union of balls of radius $A_0=R^{o(1)}$ about
these points. Up to a negligible error we have
\begin{equation}\label{samplingineq}
 \sum_{b\ {\rm in\ this\ group}}|F_1(b)F_2(b)|^2
                   \lesssim\int_Y |S_1S_2|^2 .
\end{equation}
Indeed the error is bounded by a polynomial in $R$ times the integral
of $|\Phi|$ outside the ball of radius $A_0$. We make the choice of
$A_0$ as after \eqref{decay}. The multipliers are fixed throughout
this use of Fourier inversion.

\smallskip
\noindent\emph{Normalizing the separations.}
Write $d=(d_1,d_2)$ and let $a$ be the midpoint of the two centres,
up to an adjustment of at most $8d_j/K$ in coordinate $j$ specified
below. Make the change
\begin{align*}
 \zeta&=a+d\omega,\qquad X'=d(X+T\nabla\phi(a)),\qquad T'=\Delta T,\\
 \omega_v&=(\zeta_v-a)/d,\qquad Z_v'=d Z_v .
\end{align*}
Then $\dd X\dd T=\Delta^{-2}\dd X'\dd T'$. Moreover
\begin{equation}\label{shear}
 X'-Z_v'+T'\nabla\phi(\omega_v)
                 =d\big(X-Z_v+T\nabla\phi(\zeta_v)\big).
\end{equation}
By \eqref{adapt}, after removal of a common modulation and absorption
of a constant of modulus one into each $b_v$, \eqref{packet} becomes
\begin{equation}\label{normalpacket}
 b_v K^2\int e((X'-Z_v')\cdot\omega+T'\phi(\omega))
       \chi(K(\omega-\omega_v))m_i(a+d\omega)\dd\omega .
\end{equation}
Notice that the two widths in \eqref{normalpacket} are
exactly $1/K$, and $0\leq T'<K^2$ at the samples.

For completeness, the following choice puts the supports inside the
squares of the grid used in \cite{KW}. Put $L=K/8$. The two coordinates
of $K\zeta_v/d$ are integers. Split each family into the $8^2$ residue
classes of this vector modulo $8$. By Cauchy--Schwarz it suffices
to estimate each pair of classes separately, at an absolute cost.
For a fixed pair choose $Ka_j/d_j$ to be an integer so that the
two residues of $K\omega_{v,j}$ both belong to $\{2,3,4,5,6\}$.
This is possible since each class excludes only three of the eight
residues for the translation. The nearest such choice satisfies the
adjustment stated above. Thus the whole frequency support of each
term lies inside a square $\alpha+[0,L^{-1}]^2$, $\alpha\in L^{-1}\Z^2$.
In each coordinate the two transformed centres are separated by
between $1/8$ and $1/4$ by \eqref{separate}. The respective half-widths
are at most $1/(4C_1)$ before enlargement by $O(1/L)$. Consequently
the squares of the two families lie in two fixed-size transverse
squares in $[-1,1]^2$.

\smallskip
\noindent\emph{Expansion in the packets of \eqref{profile}.}
Take a Schwartz function $\Psi$ bounded away from zero on $[-100,100]$
with $\supp\wh\Psi\subset[-1/2,1/2]$. Such a function is obtained by
dilating the inverse Fourier transform of a smooth bump of nonzero
integral. Multiply both sums by $\Psi(T'/L^2)$. This is harmless on the
image $Y'$ of $Y$ since $K^2=64L^2$ and $A_0=o(L)$.

For a term in the square with corner $\alpha$, put
\[
 y=A_\alpha(X',T'),\qquad y_v=(Z_v'/L,0).
\]
On setting $\sigma=L(\omega-\alpha)$ in \eqref{normalpacket}, the
term including the time cutoff takes the form
\[
 e(X'\cdot\alpha+T'\phi(\alpha))\,g_v(y-y_v).
\]
Indeed, apart from a scalar of modulus $64|b_v|$, the function
$g_v(y)$ is
\[
 \Psi(y_3)\int e(y_1\sigma_1+y_2\sigma_2+y_3\sigma_1\sigma_2)
 \chi(8\sigma+K(\alpha-\omega_v))
 m_i(a+d(\alpha+\sigma/L))\dd\sigma .
\]
The integrand is supported in $[0,1]^2$ in $\sigma$, and the derivatives
of its amplitude are bounded uniformly since $Hd_j/L\lesssim H/K$.
It follows that
\begin{equation}\label{newdecay}
 \supp\wh g_v\subset[0,1]^2\times[-2,2],\qquad
 |g_v(y)|\lesssim_N \lambda_i\ip{y}^{-N}.
\end{equation}
For the second assertion one integrates by parts in $\sigma$, using the
rapid decrease of $\Psi$ to absorb the powers of $y_3$.

For each $\alpha$ in one family let $g_\alpha(y)=\sum_v g_v(y-y_v)$,
where the sum is over its columns in this square. Fourier series give
\[
  g_\alpha(y)=\sum_{h\in\Z^3}\gamma_{\alpha,h}\psi(8y-h),
       \qquad \gamma_{\alpha,h}=g_\alpha(h/8).
\]
To verify this, the Fourier transform of $g_\alpha(\,\cdot\,/8)$
is supported in $[-1/4,1/4]^3$ by \eqref{newdecay}. Expand this
transform on $[-1/2,1/2]^3$, multiply the series by $\wh\psi$ and
invert. We have obtained the precise packets of \eqref{profile}.
In particular columns giving the same label have been added before
taking its norm.

For the chosen residue class a square has only one possible $\omega_v$.
For this frequency the points $Z_v'$ lie on the lattice
$\frac18(d_1L_1,d_2L_2)\Z^2=L\Z^2$. Therefore
\begin{align*}
 |\gamma_{\alpha,h}|&\lesssim_N\lambda_i
             \sum_{v\ {\rm in\ the\ square}}\ip{h/8-y_v}^{-N},\\
 \sup_{\alpha,h}|\gamma_{\alpha,h}|&\lesssim\lambda_i,\qquad
 \sum_{\alpha,h}|\gamma_{\alpha,h}|\lesssim\#P_i^0\lambda_i .
\end{align*}
The first bound in the second line follows by summing on the spatial
lattice, and the second by summing over $h$ first. Since the Jacobian
of $A_\alpha$ is $L^{-4}$, the packets $P_{\alpha,h}$ including their
coefficients satisfy
\begin{equation}\label{normpacket}
  \sum_{\alpha,h}\|P_{\alpha,h}\|_4^4
        \lesssim L^4\sum_{\alpha,h}|\gamma_{\alpha,h}|^4
        \lesssim L^4\#P_i^0\lambda_i^4 .
\end{equation}
Retain only labels for which $|h/8-y_v|\leq A_0$ for at least one
column $v$ in this square. By \eqref{newdecay} the sum of the absolute
values of the omitted coefficients is
$O_N(\lambda_i\#P_i^0 A_0^{3-N})$. This gives a negligible error on
$Y'$ since its volume and the sums are polynomially bounded.

\smallskip
\noindent\emph{Counting the tubes.}
Cover $Y'$ by balls of radius $L$ from a regular grid, taking only balls
which meet $Y'$. They split into a bounded number of disjoint families.
For one such ball take a sample whose transformed $A_0$-neighbourhood
meets it. The forward linear change has bounded norm, so this sample
is within $O(L)$ of the entire ball. If an enlarged tube with label
$(\alpha,h)$ meets this ball, then at the transformed sample
$(X',T')$ we have
\[
 |A_\alpha(X',T')-h/8|_\infty\lesssim 1+L^\beta.
\]
Choose a column $v$ giving the retention of this label. We have
$|\omega_v-\alpha|\lesssim L^{-1}$ and $|T'|\leq64L^2$.
Consequently
\[
 |X'-Z_v'+T'\nabla\phi(\omega_v)|
             \lesssim (1+L^\beta+A_0)L .
\]
By \eqref{shear}, in the original child coordinates the distance in
coordinate $j$ is $O((1+L^\beta+A_0)L/d_j)$.
In fact
\[
 X-Z_v+T\nabla\phi(\zeta_v)
   =\big(z-z_v-(t-t_0)U_v\big)/\rad_c .
\]
Since $L/d_j=L_j/8$ and $w_{p,j}=L_j w_{c,j}$, this is the
bound required in \eqref{near}, provided $A_*$ is chosen greater than a sufficiently
large constant times $1+L^\beta+A_0$. The frequency condition is
automatic for $v\in P_i^0$. There are at most $2k_i$ choices of $v$
at this sample and $O((1+A_0)^3)$ retained labels per $v$. Since $k_i\geq1$ we may take
the maximum of one and the largest of these counts for $m_i$ in
\eqref{dw}. Thus $m_i\ls k_i$. No factor depending on $d_1/d_2$
occurs in this count.

Partition the centres of the covering balls into cubes of side $L^2/10$.
The balls corresponding to one cube lie in a ball of radius $L^2$.
On them keep just the packets whose enlarged tubes meet this larger
ball. The other packets have negligible total contribution by the
Schwartz decay in \eqref{profile}. Each enlarged tube meets
$O((1+L^\beta)^3)$ such larger balls, since its diameter is
$O((1+L^\beta)L^2)$. Apply \eqref{dw} for each cube and colour,
and use Cauchy--Schwarz to sum over the cubes. By \eqref{normpacket}
the resulting upper bound in the primed coordinates is
\[
 R^{o(1)}L^4(k_1k_2)^{1/2}\prod_{i=1}^2(\#P_i^0\lambda_i^4)^{1/2}.
\]
For fixed $n,\eta$, $L$ grows like a fixed positive power of $R$.
One first takes the loss in \eqref{dw} small and fixed and the allowed
$\beta$ smaller still. Taking the losses to zero by the procedure
following \eqref{decay} gives the stated subpower factors. These
choices, including $A_*$, are uniform in all the column sets and are
made before the selection in Lemma~\ref{select}.

Returning to \eqref{samplingineq} costs the Jacobian
$\Delta^{-2}$, and $\Delta^{-2}L^4\leq M^2$. For a fixed pair of
small squares sum in the parent intervals and child frequencies
by Cauchy--Schwarz. Each column belongs to one parent interval and
meets $O(1)$ child windows. There are $O(H^4)$ ordered pairs of
small squares. This proves \eqref{sample}, since the negligible errors
can be absorbed using the polynomial lower bounds for the amplitudes.
\end{proof}

\section{Paths of packets and the number of times}\label{paths}

We start with a set of indices for which $\ang=(1,1)$, $\nu=0$,
$0\leq t<R$ and $|z|_\infty\leq R$, and on which the absolute
values of the coefficients belong to a single dyadic interval
$[\lambda,2\lambda)$ with $\lambda\geq R^{-B_1}$, for fixed $B_1$.
Apply Lemma~\ref{select} successively until $r\geq R$ for the first
time. At each step
\[
 H\leq M\leq K^2H^2,\qquad \Lambda\leq M^{C\eta}
\]
for large $R$, with an absolute $C$. The second inequality holds
since in the separated case $M\geq K^2/32^2$ and only this case
costs a power of $H$. The number of steps is bounded in terms of
$n,\eta$. At the last step $R\leq r\leq RK^2H^2\leq R^2$ and there
is only one time interval, namely $[0,r)$.

All the bounds needed to continue the construction are polynomial.
Indeed, the velocities are bounded since the frequency windows meet
$D$, and \eqref{near} bounds the positions. A child has at most
$R^{o(1)}M$ adjacent parents. Thus \eqref{large} gives
$\lambda_c\ls MH^2\lambda_p$ in the separated case and we already have
$\lambda_c\ls\lambda_p$ in the other case. Since the product of the
ratios $M$ is at most $R^2$, all reciprocal amplitudes are bounded
by a fixed power of $R$ as well.

Number the resulting collections $Q_0,\ldots,Q_J$ in the reverse
order, starting with the longest time interval. Write $N_i=\#Q_i$,
$r_i,\lambda_i,d_i,G_i$ for the quantities at stage $i$, and let
$k_i$ be the number of parents per child up to factors $R^{o(1)}$
between stages $i-1$ and $i$. We have $r_J=1$. For $a<b$ put
\[
 M_{ab}=r_a/r_b,\qquad k_{ab}=\prod_{a<i\leq b}k_i .
\]
A path is a sequence of indices joined by the chosen edges. Write
$V_i$ for its index at stage $i$ and $I_i=I_{V_i}$. A segment from
$a$ to $b$ includes both end indices. We may pass to subsequences
so that $J$ and the types of subdivisions are fixed.

\begin{lemma}\label{pathslemma}
The choices can be made so that \eqref{stableeq} holds at every
stage and there is a collection $\Pp$ of paths with
$\#\Pp\eqs N_J k_{0J}$ having the following properties.
\begin{enumerate}
\item For each index at $a$ there are at most $R^{o(1)}N_b k_{ab}/N_a$
segments starting there and ending at $b$. For each index at $b$
there are at most $R^{o(1)}k_{ab}$ segments ending there. If $I_b$ is
specified, the number starting at a given index at $a$ is at most
\begin{equation}\label{fixed}
       R^{o(1)} M_{ab}^{1+C\eta} k_{ab}\lambda_a^2/\lambda_b^2 .
\end{equation}
\item For each $a<b$ there is a number $P_{ab}$, $1\leq P_{ab}\leq M_{ab}$,
such that for each occurring $V_a$ the number of possible intervals
$I_b$ is $R^{o(1)}P_{ab}$. Each occurring pair $(V_a,I_b)$ is on
$R^{o(1)}\#\Pp/(N_aP_{ab})$ paths. For $a<b<c$ we have
\begin{equation}\label{super}
                   P_{ab}P_{bc}\ls P_{ac}.
\end{equation}
\end{enumerate}
\end{lemma}

\begin{proof}
For the first assertion multiply the two degree estimates of
Lemma~\ref{select} along the segment. For \eqref{fixed} observe
that $I_b$ determines all preceding intervals in the segment.
Hence we may multiply \eqref{timebound} at every step.

We describe how to choose large subsets without losing a power of
$R$ in the number of paths. Suppose $R^{o(1)}N_J k_{iJ}$ paths from
$i$ to $J$ have been chosen, starting with the trivial paths if
$i=J$. At most $R^{o(1)}N_J k_{iJ}/N_i$ of them start at any one index. Discard starting indices carrying fewer than
half the mean number. A large set of indices remains and each carries
the mean number up to a factor $R^{o(1)}$. Apply Lemma~\ref{stable}
to this set and then Lemma~\ref{select} if $i>0$. The retained
indices still carry $R^{o(1)}N_J k_{iJ}$ paths. Prepending all their
chosen incoming edges gives $R^{o(1)}N_J k_{i-1,J}$ paths.
At $i=0$ only the density selection is needed.
At most
$R^{o(1)}k_{0i}N_J k_{iJ}/N_i$ paths pass through any one index at $i$, so every subsequent large selection of
paths uses a large set of indices at each stage. We may replace $Q_i$
by the indices still occurring. This preserves \eqref{stableeq}
and all upper bounds up to factors $R^{o(1)}$.

We next make the numbers of paths with specified data comparable.
Use the finite list of maps taking a path to $V_i$, to $(V_a,I_b)$,
to its initial segment ending at $i$, or to its final segment
starting at $i$. Classify each path according to the dyadic sizes
of the fibres containing it for all the maps. A common class has
at least $(1+\log R)^{-C'}$ of the paths, with $C'$ fixed for
fixed $n,\eta$. If the original dyadic lower bound for a map was
$u$, delete any remaining fibre of size less than
$u/(1+\log R)^{C'+2}$. Repeat for the whole list until no such
fibre remains. For each map at most the original number of paths
divided by $(1+\log R)^{C'+2}$ paths are removed, since a fibre is
deleted at most once. Thus all nonempty fibres for any one map
now have comparable sizes up to factors $R^{o(1)}$.

It follows that each occurring $V_a$ is on $R^{o(1)}\#\Pp/N_a$ paths.
Comparison with the fibres of $(V_a,I_b)$ gives the assertion about
$P_{ab}$, taking it to be the maximum number of possible intervals.
To see \eqref{super} directly, put $Z=\#\Pp$ and fix $a<b<c$.
There are at most $R^{o(1)}N_b k_{0b}$ initial segments ending at $b$
and at most $R^{o(1)}N_J k_{bJ}$ final segments starting there.
Each initial segment has at most $R^{o(1)}N_J k_{bJ}/N_b$ completions
and each final segment at most $R^{o(1)}k_{0b}$. Since
$Z\eqs N_J k_{0b}k_{bJ}$, the uniformity just obtained gives,
respectively, $R^{o(1)}N_J k_{bJ}/N_b$ and $R^{o(1)}k_{0b}$
completions for each occurring segment.

Fix $(V_a,I_c)$. Then $I_b$ is determined. The number of possible
initial segments ending at $b$ with this $(V_a,I_b)$ is at most
\[
 R^{o(1)}\frac{Z}{N_a P_{ab}}\frac{N_b}{N_J k_{bJ}}.
\]
Each such segment determines $V_b$. The number of final segments
starting there with the prescribed $I_c$ is at most
\[
 R^{o(1)}\frac{Z}{N_b P_{bc}}\frac1{k_{0b}} .
\]
Multiplying gives at most $R^{o(1)}Z/(N_aP_{ab}P_{bc})$ paths.
The number of paths for an occurring $(V_a,I_c)$ is
$R^{o(1)}Z/(N_aP_{ac})$. This proves \eqref{super}.
\end{proof}

We use $P_{aa}=k_{aa}=M_{aa}=1$ throughout. One further consequence
will be useful. Given a starting index at $a$, the uniform measure
on the possible $I_b$ induces at each $a\leq i\leq b$ a measure on
the intervals $I_i$ with
\begin{equation}\label{prefixes}
 \#\{I_i\text{ occurring}\}\eqs P_{ai},\qquad
 \max_{I_i}\Pr(I_i\mid V_a)\ls P_{ai}^{-1}.
\end{equation}
Indeed the measure obtained by choosing a uniform path through this
index has both properties by the lemma. Its weights on the possible
$I_b$ differ from the uniform weights by at most factors $R^{o(1)}$.

\begin{lemma}\label{mass}
For $a<b$ put $M=M_{ab}$, $P=P_{ab}$ and $k=k_{ab}$.
Every large subset of $\Pp$ contains $R^{o(1)}N_b k$ different
segments from $a$ to $b$. Moreover
\begin{align}
 N_b\lambda_b^2&\ls M^{1+C\eta}P N_a\lambda_a^2,\label{second}\\
 N_b\lambda_b^4&\ls M^{2+C\eta}k N_a\lambda_a^4,\label{fourthpath}\\
 (G_b/G_a)^2&\ls M^{C\eta} Pk\,d_b/d_a.\label{product}
\end{align}
\end{lemma}
\begin{proof}
Each segment occurs in at most $R^{o(1)}k_{0a}N_J k_{bJ}/N_b$ paths,
which proves the lower bound for the number of segments. The upper
bound follows by counting backwards from $b$. Counting instead from
$a$, there are at most $P$ possible times per index. Thus \eqref{fixed}
gives
\[
 N_b k\ls N_a P M^{1+C\eta}k\lambda_a^2/\lambda_b^2 .
\]
This is \eqref{second}. Multiplying \eqref{fourth} for the intervening
steps gives \eqref{fourthpath}. Multiplying these two estimates gives
\eqref{product}, since $G_i^2=r_i^3 N_i^2\lambda_i^6 d_i$.
Here and below $C$ denotes an absolute constant which may increase.
\end{proof}

\section{Comparison of the densities}\label{capacity}

Fix $a<b$ and use the notation $M,P,k$ of Lemma~\ref{mass}.
Denote the matrices and weights of Section~\ref{frames} at stage $i$
by $A_i,W_i$. We write $v$ and $l$ for the first and last indices
of a segment from $a$ to $b$.

\begin{lemma}\label{locations}
For any such segment
\begin{equation}\label{endpoint}
 U_l-U_v\in R^{o(1)}[\vel_b],\qquad
 z_l-z_v-(t_l-t_v)U_v\in R^{o(1)}[\rad_a].
\end{equation}
Each pair $v,l$ occurs as the endpoints of at most $R^{o(1)}$
different segments. If $F$ is admissible at $b$, it is admissible
at $a$ and
\begin{equation}\label{weight}
                   W_a(F)\leq M^\kappa W_b(F).
\end{equation}
\end{lemma}
\begin{proof}
The velocity widths increase and the spatial widths decrease as
we go from $a$ to $b$. This proves the first inclusion by summing
\eqref{near}. A change in velocity on entering stage $i$ affects the
remaining displacement for a time of at most $r_i$. Its contribution
is therefore in a fixed multiple of $r_i[\vel_i]=[\rad_i]$.
Adding these errors and the position errors in \eqref{near} gives
the second inclusion.

At each intermediate stage the time interval is determined by $I_l$.
Applying the first inclusion up to that stage gives at most $R^{o(1)}$
possible velocities on its grid. For each of them apply the second
inclusion from that stage to $b$ to get at most $R^{o(1)}$ positions.
There are a bounded number of stages. This proves the assertion
about segments.

The ellipse inscribed in $[\vel_a]$ is contained in the corresponding
one at $b$. Moreover $A_a A_b^{-1}$ has determinant one and the ratio
of its largest to its smallest singular value is at most $M$, since
$\rho_{b,j}/\rho_{a,j}\geq1$ and their product is $M$. Now $W$ is
the product of the semiaxes times their ratio raised to $\kappa$.
This proves \eqref{weight}.
\end{proof}

We first give a bound requiring no condition on the times.

\begin{lemma}\label{elementary}
For every $a<b$ we have
\begin{equation}\label{basecap}
                 G_b/G_a\ls P M^{\kappa/2+C\eta}.
\end{equation}
\end{lemma}
\begin{proof}
By Lemmas~\ref{pathslemma} and \ref{mass} there are $R^{o(1)}N_b k$
segments and each index at $b$ has at most $R^{o(1)}k$ incoming segments.
Retaining indices with at least half the mean number leaves a large
subset of $Q_b$ with at least $R^{-o(1)}k$ incoming segments at each index.
By \eqref{stableeq} it suffices to test the density of this subset.

Fix $I_l$ and a test of shape $F$ at $b$. The interval $I_v$ is
fixed. By \eqref{endpoint} the starting velocities lie in a translate
of $R^{o(1)}F$ and the starting positions in a translate of
$R^{o(1)}r_a F$. Indeed, $[\vel_b]\subset\sqrt2 F$ and the variation
of $(t_l-t_v)U_v$ is contained in an enlargement of $r_aF$ of this
size. There are at most $R^{o(1)}d_a W_a(F)$ possible starting indices.
Use \eqref{fixed} for each one, divide by the incoming count and
then use \eqref{weight}. This gives
\[
 d_b\ls M^{1+\kappa+C\eta}(\lambda_a^2/\lambda_b^2)d_a .
\]
Substitution in \eqref{G} together with \eqref{second} proves
\eqref{basecap}.
\end{proof}

For a starting index $v$ let $\T_v$ be the set of numbers
\[
        t=\frac{t_l-t_v}{r_a}
\]
arising from paths through $v$. These are points of the mesh $1/M$
in $[0,1)$. Thus $\#\T_v\eqs P$.

\begin{lemma}\label{regular}
Suppose $\lim\log_R M>0$. Fix $0<s\leq1$ and $\zeta>0$ and take
$\epsilon_0$ as in External input~\ref{geo}. Suppose the uniform
measure on each $\T_v$ satisfies \eqref{timereg}. Then
\begin{align}
 d_b/d_a&\ls k^{-1}P M^{-2s+11\kappa+\zeta},\label{densitygain}\\
 G_b/G_a&\ls M^{(11\kappa+\zeta)/2+\epsilon_0+C\eta}.\label{gain}
\end{align}
\end{lemma}
\begin{proof}
Fix a starting interval $I$ of length $r_a$ and form the set of
pairs
\[
 \Gamma_I=\{(v,t): I_v=I,\ t\in\T_v\}.
\]
Use Lemma~\ref{atoms} with vectors $A_a U_v,A_a z_v/r_a$ and
$\delta=r_a^{-1/2}$. For each ellipse of minor axis at least
$\delta$, the required initial count is bounded by $d_a W(F)$
by the definition of $d_a$. We may replace $P$ in that lemma by
$R^{o(1)}P$.

We specify the upper bound $B$ in Lemma~\ref{atoms}. In computing
the density of any nonempty subset of $Q_b$, tests with $W_b(F)>N_b$
can be omitted, since a singleton gives density at least $r_b\geq1$.
For the other tests the minor semiaxis of $A_b F$ is at least
$r_b^{-1/2}$. Consequently the major semiaxis is polynomially bounded
in $R$. This is also true after applying $A_a A_b^{-1}$, increasing
both semiaxes to at least $M\delta$ and allowing a further factor
$R^{o(1)}$. The vectors above are polynomially bounded as well.
Since $\lim\log_R M>0$, a fixed power of $M$ bounds all these
quantities. We take $B$ to be such a power.

Select the pairs given by Lemma~\ref{atoms} separately in each
nonempty $\Gamma_I$. For a fixed terminal interval $I_l$ the starting
interval and $t$ are both determined. Thus for any ellipse $F_0$
in the allowed range $M\delta\leq w\leq L\leq B$, the number of
selected starting indices satisfying
\begin{equation}\label{starttest}
 A_a U_v\in u+F_0,\qquad
 A_a(z_v+(t_l-t_v)U_v)\in z+r_b F_0
\end{equation}
is at most
\begin{equation}\label{represented}
       R^{o(1)} d_a P M^{-1-2s+10\kappa+\zeta} W(F_0).
\end{equation}
Here the factor $r_b$ in the second test follows from $r_a/M=r_b$.

Keep all the paths corresponding to the selected pairs. The union
of the selected pairs is large by uniformity in Lemma~\ref{atoms}.
Each pair is on $R^{o(1)}\#\Pp/(N_aP)$ paths by Lemma~\ref{pathslemma}.
Hence the paths kept form a large subset of $\Pp$. Lemma~\ref{mass}
shows that they contain $R^{o(1)}N_b k$ segments from $a$ to $b$.
As in Lemma~\ref{elementary} we obtain a large subset $Q_b'$ of $Q_b$
each of whose indices is the endpoint of at least $R^{-o(1)}k$ of these segments.
All these choices have been made before fixing a density test.

Now fix a test of shape $F$ on $Q_b'$ in a terminal interval.
Let $e_1\geq e_2$ be the semiaxes of $A_a F$. Take $F_0$ with the
same axes and semiaxes
\[
                   f_j=\max(e_j,M\delta),\qquad j=1,2 .
\]
By \eqref{endpoint} the corresponding starting indices satisfy
\eqref{starttest} up to enlargements by $R^{o(1)}$. In fact the
velocity error is contained in $R^{o(1)}A_aF$ and the position
error after applying $A_a$ is at most
$R^{o(1)}r_a\delta=R^{o(1)}r_b M\delta$.

We count the possible terminal indices for a fixed starting index.
There are at most $R^{o(1)}$ possible terminal velocities by
\eqref{endpoint}. For any one of these, $A_a z_l$ lies in the
intersection of a translate of $r_b A_a F$ and a disk of radius
$R^{o(1)}r_a\delta$ about the predicted position. Put a fundamental
parallelogram of the transformed position lattice about each such
point. These parallelograms have disjoint interiors and area $r_b/64$.
Each centred parallelogram fits in a constant multiple of both
centred sets since $[\rad_b]\subset\sqrt2 r_b F$ and
$[\rad_b]\subset[\rad_a]$. Projecting the enlarged intersection
onto the two axes of $A_a F$, we see that the number of positions
is at most
\begin{equation}\label{cellcount}
 R^{o(1)}\frac1{r_b}\prod_{j=1}^2\min(r_b e_j,r_a\delta)
       =R^{o(1)} M\,\frac{e_1e_2}{f_1f_2}.
\end{equation}
In the last equality we used $r_b(M\delta)^2=M$. This argument
also applies when the axes of $F$ are oblique to the lattice.

By Lemma~\ref{locations} each endpoint pair gives at most $R^{o(1)}$
segments. On multiplying \eqref{represented} by \eqref{cellcount}
the weight that occurs is
\[
 W(F_0)\frac{e_1e_2}{f_1f_2}
 = e_1e_2(f_1/f_2)^\kappa
 \leq W_a(F)\leq M^\kappa W_b(F).
\]
This is why one needs the area ratio in \eqref{cellcount}.
Dividing by the number of incoming segments and by $W_b(F)$,
and using \eqref{stableeq} for $Q_b'$, proves \eqref{densitygain}.
Finally \eqref{product} gives
\[
       (G_b/G_a)^2\ls M^{11\kappa+\zeta+C\eta}(P M^{-s})^2 .
\]
By \eqref{timereg} at the final depth, $P\leq M^{s+\epsilon_0}$.
This proves \eqref{gain}.
\end{proof}

\section{Choosing the interval of scales}\label{find}

It remains to justify the hypothesis about time in Lemma~\ref{regular}.
We have no reason to expect it on the whole range of scales. We show
that if $G$ increases by a fixed power of $R$, then on some interval
of scales the times have the required distribution and $G$ still
increases by a fixed power of the ratio of the scales.

\begin{proposition}\label{nogrowth}
Given $\sigma>0$, we can choose $\kappa,\eta>0$ sufficiently small
and then $n$ sufficiently large so that
\begin{equation}\label{growth}
                         G_J\ls R^\sigma G_0 .
\end{equation}
\end{proposition}

\begin{proof}
We may suppose $0<\sigma<1$. Choose $\kappa,\eta,\zeta>0$ so small that
\begin{equation}\label{small}
 \kappa/2+C\eta<\sigma/16,\qquad
 (11\kappa+\zeta)/2+C\eta<\sigma/16 ,
\end{equation}
using the constants of \eqref{basecap} and \eqref{gain}. Suppose for
arbitrarily large $n$ we have sequences with $G_J/G_0\geq R^\sigma$.
For each such $n$ first let $R$ tend to infinity along its sequence.
Place stage $i$ at the point $x_i=1-\log_R r_i$. Then $x_J=1$,
$-2/n\leq x_0\leq0$ and consecutive gaps are at most $2/n$ for
large $R$. Pass to a subsequence so that the $x_i$ and
\[
       \log_R P_{ab},\qquad \log_R(G_b/G_a)
\]
have limits for all $a\leq b$. The second quantities are bounded
above by \eqref{basecap}. They are bounded below by applying the
same estimate to the two complementary intervals and using the
lower bound on $G_J/G_0$.

Map the dyadic rationals in $[0,1]$ in increasing order to nearest
limiting stage positions, taking $0$ to stage $0$ and $1$ to stage
$J$. For points $x\leq y$ whose stages are $a,b$, pass to a common
subsequence as $n\to\infty$ on which the two limits above converge
to $\ell(x,y)$ and $g(x,y)$, respectively. This involves countably
many pairs. By \eqref{super}, \eqref{basecap} and the identity
$G_c/G_a=(G_b/G_a)(G_c/G_b)$, for $x\leq y\leq z$ we have
\begin{align}
 0\leq\ell(x,y)&\leq y-x,\qquad
 \ell(x,z)\geq \ell(x,y)+\ell(y,z),\label{limitl}\\
 g(0,1)&\geq\sigma,\qquad
 g(x,z)=g(x,y)+g(y,z),\notag\\
 g(x,y)&\leq \ell(x,y)+(\kappa/2+C\eta)(y-x).\label{limitg}
\end{align}
For an interval $I=[x,y]$ with dyadic endpoints abbreviate these
functions by $\ell(I)$ and $g(I)$.

\smallskip
\noindent\emph{An elementary differentiation argument.}
For each dyadic interval $I$ put
\[
 \mu(I)=\lim_{m\to\infty}
       \sum_{\substack{J'\in\mathcal D_m\\J'\subset I}}\ell(J').
\]
Endpoints do not affect the subdivisions here. By \eqref{limitl}
the sums decrease and are nonnegative. Thus $\mu$ is additive on
dyadic subdivisions and $0\leq\mu(I)\leq |I|$. Its distribution
function, defined first at dyadic rationals by finite addition,
extends to a nondecreasing Lipschitz function with Lipschitz constant
one. Hence $\mu(I)=\int_I s(t)\dd t$ with $0\leq s(t)\leq1$ almost
everywhere. Put $s_I=\mu(I)/|I|$ and
\[
             D(I)=\ell(I)-\mu(I)+\int_I|s(t)-s_I|\dd t.
\]
We have
\begin{equation}\label{diff}
               \sum_{I\in\mathcal D_m}D(I)\longrightarrow0 .
\end{equation}
Indeed the sum of the first two terms tends to zero by the definition
of $\mu([0,1])$. The last follows from convergence in $L^1$ of the
dyadic averages of $s$, which one sees by approximating $s$ in $L^1$
by continuous functions. For every dyadic $u\in I=[x,y]$,
\[
 \mu([x,u])\leq\ell(x,u)\leq\ell(I)-\mu([u,y])
\]
by \eqref{limitl}, using finite dyadic subdivisions on either side
of $u$. Consequently
\begin{equation}\label{flat}
              |\ell(x,u)-s_I(u-x)|\leq D(I)
\end{equation}
simultaneously for all these $u$.

Since $g(I)\leq2|I|$, the intervals with $g(I)\geq\sigma |I|/2$
have total length at least $\sigma/4$ at every depth, by additivity.
By \eqref{diff} we can choose among them intervals $I_j=[x_j,y_j]$
with $D(I_j)/|I_j|\to0$. Pass to a subsequence with $s_{I_j}\to s_*$.
By \eqref{small} and \eqref{limitg} we have $s_*\geq\sigma/3$.
It follows from \eqref{flat} that
\begin{equation}\label{linear}
 \sup_{\substack{u\in I_j\\u\ {\rm dyadic}}}
 |\ell(x_j,u)-s_*(u-x_j)|=o(|I_j|).
\end{equation}

\smallskip
\noindent\emph{Passage back to the finite collections.}
Take $\epsilon_0$ for $s_*,\kappa,\zeta$ in External input~\ref{geo},
decreasing it so that $\epsilon_0<\sigma/16$. Choose one interval
$I_j$ in \eqref{linear} with error at most $\epsilon_0|I_j|/100$.
Fix a dyadic subdivision of this interval with mesh smaller than
$\epsilon_0|I_j|/100$. There are now only finitely many endpoints
to consider. Choose $n$ large in the outer subsequence, and then $R$
large along the sequence for this fixed $n$, so that the errors in
the positions and the two limiting functions at these points are
each less than $\epsilon_0|I_j|/100$.

Let $a,b$ be the stages corresponding to the endpoints of $I_j$,
and $M=M_{ab}$. The limit of $\log_R M$ is positive and
\begin{equation}\label{contradict}
              \log_R(G_b/G_a)\geq(\sigma/3)\log_R M .
\end{equation}
For every stage $i$ at a subdivision point we have
\[
 |\log_R P_{ai}-s_*\log_R(r_a/r_i)|
                    \leq(\epsilon_0/2)\log_R M .
\]
The dyadic intervals of depth $\log_2(r_a/r_i)$ for the normalized
terminal time are precisely the intervals $I_i$ inside $I_a$
after translation and division by $r_a$. Thus \eqref{prefixes}
gives both estimates of \eqref{timereg} at the subdivision points,
with error exponent at most $3\epsilon_0/4$ for large $R$.
At any intervening depth the support count is bounded by the one
at the next listed depth, and the maximal mass by the one at the
preceding depth. The gap is at most $(\epsilon_0/4)\log_2 M$.
This proves \eqref{timereg} at every depth.

We may now use Lemma~\ref{regular}, since $n$ and the chosen interval
were fixed before taking the final limit in $R$. By \eqref{small}
the exponent in \eqref{gain} is less than $\sigma/8$. This
contradicts \eqref{contradict} and proves the proposition.
\end{proof}

\section{The local and global estimates}\label{remove}

For a dyadic integer $R\geq2$ put
\[
 \B_R=\{(z,t)\in\Z^2\times\Z:|z|_\infty\leq R,\ 0\leq t<R\}.
\]
For each $\ang$ with dyadic entries at most one and $R\leq r\leq R^2$
let
\[
 \E_{\ang,R}(f)=
 r\sum_{\substack{I_v=[0,r),\ |z_v|_\infty\leq R^4\\
                   \supp\chi_v\cap D\ne\varnothing}}|c_v(f)|^2,\qquad
 \E_R(f)=\sum_{\ang}\E_{\ang,R}(f).
\]
There are $O((1+\log R)^2)$ choices of $\ang$. It follows from
\eqref{parseval} that
\begin{equation}\label{energy}
          \E_R(f)\lesssim(1+\log R)^2\|f\|_2^2 .
\end{equation}
It will be useful in removing the loss to keep the sum defining
$\E_R(f)$ localized in position.

\begin{proposition}\label{discrete}
For every $\eps>0$ and $A>0$, if $\|f\|_\infty\leq1$ and
$\supp f\subset D$, then
\begin{equation}\label{localest}
 \sum_{(z,t)\in\B_R}|Ef(z,t)|^3
       \lesssim_{\eps,A} R^\eps\E_R(f)+R^{-A}.
\end{equation}
\end{proposition}
\begin{proof}
Otherwise we may take a sequence $R\to\infty$ along which the ratio
of the two sides tends to infinity. The points with
$|Ef(z,t)|<R^{-A-10}$ contribute $O(R^{-A})$. Retain a dyadic class
of the other values carrying at least a constant times
$(1+\log R)^{-1}$ of their cubic sum. The values in this class are coefficients
of the form \eqref{coeff} with $\ang=(1,1)$ and $\nu_b=0$ since
$\chi=1$ on $D$ and $\Z^2\subset\frac18\Z^2$.

Apply the construction of Section~\ref{paths} with
$\sigma=\min(\eps/2,1/2)$ in Proposition~\ref{nogrowth}. The retained
set at $J$ is large, so the cubic sum over the chosen class is at most
$R^{o(1)}N_J\lambda_J^3\leq R^{o(1)}G_J$. At stage zero every occurring index
has $|z_v|_\infty\leq R^4$ for large $R$ by \eqref{endpoint}, the
bounded velocities and $r_0\leq R^2$. By \eqref{root},
$G_0\lesssim\E_R(f)$. This and \eqref{growth} give the contradiction.
\end{proof}

\begin{proof}[Proof of Theorem~\ref{local}]
For $a=(z_0,t_0)$ put $f_a(\xi)=f(\xi)e(z_0\cdot\xi+t_0\phi(\xi))$.
Then $Ef_a(z,t)=Ef(z+z_0,t+t_0)$. Apply Proposition~\ref{discrete} to $f_a$
and integrate over a translate of $[0,1)^3$. By \eqref{energy},
using a smaller loss at the beginning, this gives
\[
 \int_{B_R}|Ef|^3\lesssim_\eps R^\eps\|f\|_2^2+R^{-9}
\]
for $\|f\|_\infty\leq1$, since a bounded number of such boxes cover
$B_R$ after increasing $R$ to the next dyadic scale. When
$\|f\|_2^2\geq R^{-8}$ the last term is absorbed. Otherwise use
$\|Ef\|_\infty\leq |D|^{1/2}\|f\|_2$ and
$R^3\|f\|_2^3\leq\|f\|_2^2$. Homogeneity gives \eqref{cubic} for
functions supported in $D$.

For any $a\in\R^2$ translation of the frequency by $a$ changes the
extension, up to a modulation, by the shear
$(z,t)\mapsto(z+t\nabla\phi(a),t)$. Partition $[-1,1]^2$ into a
fixed finite number of pieces contained in translates of $D$.
All the shears are bounded and preserve volume. Summing the estimates
on these pieces, using $|\sum_{j=1}^m u_j|^3\leq m^2\sum_j|u_j|^3$,
proves the theorem.
\end{proof}

\subsection{Removal of the loss}
We give the details of this step to keep track of the power of the
measure of the support of $f$. We use the sparse covering argument
as in \cite{Diag}.

\begin{lemma}\label{sparse}
There is an absolute constant $B_2$ such that if $a_1,\ldots,a_N$
are points of $\R^3$ with $|a_i-a_j|\geq(NR)^{B_2}$ for $i\ne j$,
then
\begin{equation}\label{energies}
       \sum_{j=1}^N \E_R(f_{a_j})\lesssim(1+\log R)^2\|f\|_2^2 .
\end{equation}
\end{lemma}

\begin{proof}
Fix $\ang$. Let $T_j$ take $f$ to the vector of $\sqrt r\,c_v(f_{a_j})$
in the definition of $\E_{\ang,R}$. Regard $T_j$ as acting on all
of $L^2(\R^2)$. In particular the condition involving $D$ selects
indices only. It does not introduce a characteristic function in
the scalar products. We have $\|T_j\|\leq8$ by \eqref{parseval}.
For $T=(T_1,\ldots,T_N)$ the diagonal blocks of $TT^*$ therefore
have bounded operator norm. An entry in an off-diagonal block is
an integral of the form
\[
   r\int\chi_v(\xi)\chi_w(\xi)
       e\big((x_i-x_j+z_v-z_w)\cdot\xi+(t_i-t_j)\phi(\xi)\big)\dd\xi,
       \qquad a_j=(x_j,t_j).
\]
Its absolute value is at most $C R^{C_2}|a_i-a_j|^{-1}$ with
$C_2$ absolute. Indeed if $|t_i-t_j|\gtrsim|a_i-a_j|$, use the
identity
\[
       \mathcal F^{-1}(e(tuv))(x,y)=|t|^{-1}e(-xy/t),
                       \qquad t\ne0,
\]
which follows by Fourier inversion in one variable in the sense
of distributions. The Fourier $L^1$ norm of the smooth amplitude
is polynomially bounded in $R$. In the complementary case, with
the comparison constant sufficiently small, the spatial part
dominates the gradient of the phase since $|z_v-z_w|\lesssim R^4$
and the frequencies are bounded. Integration by parts gives the
same estimate. Here both widths are at least $R^{-2}$.

There are at most $C R^{C_3}$ indices per point for an absolute
$C_3$. Choose $B_2$ so large that the row and column sums of the
absolute values off the diagonal blocks are bounded. The Schur test
gives $\|TT^*\|\lesssim1$. Summing over $\ang$ proves \eqref{energies}.
\end{proof}

\begin{lemma}\label{cover}
Let $\gamma>0$. Any $N\geq2$ points of a translate of $\Z^3$
can be covered by $O_\gamma(N^\gamma)$ collections of translates of
$\B_R$ in this lattice. Within a collection the scale $R$ is fixed,
$N\leq R\lesssim_\gamma N^{C_\gamma}$, and the translation vectors
are separated by at least $(NR)^{B_2}$.
\end{lemma}

\begin{proof}
Fix an integer $m>2/\gamma$. Take $S_0$ dyadic in $[N,2N)$ and let
$S_{i+1}$ be the smallest dyadic number greater than
$100(16NS_i)^{B_2+2}$. Write $n_i(x)$ for the number of given points
in the ball of radius $S_i$ about $x$. Each of our points has some
$i<m$ with $n_{i+1}(x)\leq N^{1/m}n_i(x)$, by multiplication of
successive ratios. Group the points by such an $i$ and a dyadic
interval $[b,2b)$ containing $n_i(x)$.

In each group take a maximal $3S_i$-separated set of centres.
Their $S_i$-balls are disjoint and contain at least $b$ points each.
All those with centres within $(16NS_i)^{B_2}$ of a given centre
lie in its $S_{i+1}$-ball. There are at most $2N^{1/m}$ of them.
A greedy colouring with $O(N^{1/m})$ colours therefore gives the
required separation within each colour. The $3S_i$-balls cover the
group and their lattice points are covered by translates of
$\B_{16S_i}$, shifting the time origin by $-8S_i$ at every centre.
There are $O_m(1+\log N)$ groups, and the claimed bound for $R$
follows from the fixed number of iterations.
\end{proof}

\begin{proof}[Proof of Theorem~\ref{main}]
First suppose $|f|\leq\one_F$ for a measurable subset $F$ of $D$.
Take any $N$ points of a translate of $\Z^3$ where $|Ef|>\lambda>0$.
Then $\lambda\leq |F|\leq1$. We claim that, for any $0<\beta<1$,
\begin{equation}\label{weak}
                    \lambda^3 N^{1-\beta}\lesssim_\beta |F|.
\end{equation}
If $N\leq\lambda^{-2}$, we have $\lambda^3 N\leq\lambda\leq |F|$.
Otherwise $\lambda>N^{-1/2}$. Cover the points by Lemma~\ref{cover}.
Applying \eqref{localest} and Lemma~\ref{sparse} to each collection,
and using $\|f\|_2^2\leq |F|$, gives
\[
 \lambda^3N\lesssim_{\gamma,\eps,A}
 N^{\gamma+C_\gamma\eps}(1+\log N)^2 |F|+N^{1+\gamma-A}.
\]
There are at most $N$ boxes per collection. The last term is absorbed
for large $N$ by taking $A>3+\gamma$, since $\lambda^3N>N^{-1/2}$.
Choose $\gamma<\beta/3$ and then $\eps$ so small that
$C_\gamma\eps<\beta/3$. This proves \eqref{weak}, the bounded values
of $N$ being immediate.

The estimate holds for every finite selection and thus bounds the
entire lattice count. Integrating that count over the translates in
$[0,1)^3$ gives
\[
 |\{(z,t):|Ef(z,t)|>\lambda\}|
            \lesssim_\beta (|F|\lambda^{-3})^{1/(1-\beta)} .
\]
Choose $\beta$ so that $p>3/(1-\beta)$. Integration in $\lambda$
then yields
\begin{align}
 \|Ef\|_p^p
 &\lesssim_{p,\beta}|F|^{1/(1-\beta)}
       \int_0^{|F|}\lambda^{p-1-3/(1-\beta)}\dd\lambda
 \lesssim_{p,\beta}|F|^{p-2/(1-\beta)}.\label{restricted}
\end{align}
For $q>p/(p-2)$ choose $\beta$ still smaller so that
$\alpha=1-2/(p(1-\beta))>1/q$. If $q<\infty$ and $\|f\|_q=1$,
apply \eqref{restricted} on $F_j=\{2^j\leq|f|<2^{j+1}\}$.
The sum of the $L^p$ norms is bounded by a constant times
\[
 \sum_{j<0}2^j|D|^\alpha+\sum_{j\geq0}2^{j(1-q\alpha)}<\infty .
\]
The case $q=\infty$ follows directly from \eqref{restricted}.
This proves the strict inequality range of \eqref{compact} on $D$,
and hence on every bounded rectangle by the translation argument
in the proof of Theorem~\ref{local}.

\smallskip
\noindent\emph{The line of scaling.}
We recall the precise implication we need from
\cite[Theorem 1.1]{Sto}. Suppose that
\begin{equation}\label{bilin}
          \|Ef\,Eg\|_s\lesssim\|f\|_r\|g\|_r
\end{equation}
for functions supported in unit squares whose projections on each
coordinate axis are at distance at least one, where $3/2<s<2$ and
$r/2<s<r'$. Then $E$ maps $L^{\widetilde s'}(\R^2)$ to
$L^{2\widetilde s}(\R^3)$ for every $\widetilde s>s$. In fact
in \cite{Sto} it suffices to assume \eqref{bilin} when the two
distances are one. The difference in the normalization of the
exponential amounts to a dilation by $2\pi$ in the three variables.

We recall why the estimate of Lee \cite{Lee} and Vargas \cite{Vargas}
gives \eqref{bilin} for $r=2$, $5/3<s<2$, uniformly in the two
squares. First take the squares $[-3/4,-1/4]^2$ and $[1/4,3/4]^2$.
The Hessian of $\phi$ interchanges the two coordinates and is its
own inverse. Thus if $\xi,\xi'$ belong to the first square and
$\eta,\eta'$ to the second, the expressions in (1.6) and (1.7)
of \cite{Lee} are both
\[
 |(\xi_1-\eta_1)(\xi'_2-\eta'_2)
       +(\xi_2-\eta_2)(\xi'_1-\eta'_1)|\geq1/2 .
\]
Hence \cite[Theorem 1.1]{Lee} applies with $n=2$, on replacing
$t$ by $-t$.

For the given unit squares let $a$ be the midpoint of their centres
and $d$ the difference of the centres. Since $|d_j|\geq2$, the
change $\xi=a+d\omega$ puts the supports in the two squares just
considered. Put $D=|d_1d_2|$, $F(\omega)=f(a+d\omega)$ and
$G(\omega)=g(a+d\omega)$. The corresponding change
$(z,t)\mapsto(d(z+t\nabla\phi(a)),d_1d_2t)$ has Jacobian $D^2$.
It follows that
\[
 \|Ef\,Eg\|_s=D^{2-2/s}\|EF\,EG\|_s
       \lesssim_s D^{1-2/s}\|f\|_2\|g\|_2
       \leq\|f\|_2\|g\|_2 .
\]

Fix $p>3$ and choose $3/2<s_0<\min(2,p/2)$ and
$\max(s_0,5/3)<s_1<2$. By H\"older's inequality and the estimate
just proved we have \eqref{bilin} at $(r_0,s_0)$ for any $r_0>s_0'$.
The constant is independent of the locations of the squares by
the shear identity for translations of frequency. Interpolating
with \eqref{bilin} at $(2,s_1)$ we obtain the same estimate with
\[
 \frac1s=\frac{1-\theta}{s_0}+\frac{\theta}{s_1},\qquad
 \frac1r=\frac{1-\theta}{r_0}+\frac{\theta}{2}.
\]
Take $\theta>0$ sufficiently small that $s<p/2$.
Since $1/2+1/s_1>1$, taking $r_0$ sufficiently close to $s_0'$
from above gives $1/r+1/s>1$, or $s<r'$. Also $r/2<s$ since
$s_0'/2<s_0$ and $1<s_1$. Applying Stovall's theorem with
$\widetilde s=p/2$ gives \eqref{scale}, since
$\widetilde s'=p/(p-2)$. By density $E$ extends to all of
$L^{p/(p-2)}(\R^2)$. For $f$ also in $L^1$ the bounded truncations
of $f$ on increasing balls converge in both norms. Their extensions
converge uniformly to the defining integral, so the two definitions
agree almost everywhere. Finally \eqref{compact} follows by H\"older's
inequality.
\end{proof}

\end{document}